\documentclass[11pt,a4paper]{article}
\usepackage[T1]{fontenc}
\usepackage[utf8]{inputenc}
\usepackage{lmodern}
\usepackage[margin=2.5cm]{geometry}
\usepackage{amsmath,amssymb,amsthm,booktabs,bm}
\usepackage[authoryear,round]{natbib}
\usepackage{authblk}
\usepackage[skip=6pt]{caption}
\usepackage{tikz}
\usepackage[hidelinks]{hyperref}
\newcommand{\bic}{\mathrm{BIC}}
\newtheorem{theorem}{Theorem}
\newtheorem{corollary}{Corollary}

\title{When conditional independence screening prevents structural recovery in vector autoregressions}
\author[1]{Marco Reale\thanks{Corresponding author. Email: marco.reale@canterbury.ac.nz}}
\author[2]{Anna Lin}
\author[3]{Granville Tunnicliffe Wilson}
\author[1]{Chris Price}
\author[1]{Blair~Robertson}
\affil[1]{School of Mathematics and Statistics, University of Canterbury, Private Bag 4800, Christchurch, New~Zealand}
\affil[2]{Statistics New Zealand, PO Box 2922, Wellington, New Zealand}
\affil[3]{Department of Mathematics and Statistics, Lancaster University, Lancaster LA1 4YF, United Kingdom}
\date{}

\begin{document}
\maketitle
\begin{abstract}
Screening by conditional independence narrows the search for a structural vector autoregression but can discard a true link. We characterise when this happens to the unique sparsest bivariate Gaussian model and show that it first occurs at lag order two. With three series, one lag suffices. We then study links with small partial correlations. For any fixed number of series and lags, a screen based on the Bayesian information criterion loses such a link when its partial correlation falls below a sharp threshold that does not depend on the model, and the limiting probability of recovery near the threshold is a normal probability. We propose an order-aware screen that also tests each link without conditioning on every current variable. It retains every true link with probability tending to one, even under exact cancellation, and the subsequent search recovers the structure under the same sparsity condition as an unrestricted search. Simulations agree with the theory. In larger random systems the order-aware screen improved on the unrestricted search, but a stricter penalty without a screen did better. In quarterly United States data, the Bayesian information criterion screen removes the dependence of output growth on its own past, which the order-aware screen keeps.
\end{abstract}

\section{Introduction}

Can a screen recover the conditional independence graph (CIG) exactly and still rule out the true structural model? In a structural vector autoregression (SVAR), the answer is yes. Two variables linked by a direct effect can have zero partial correlation once we condition on a third variable that both affect. Conditioning on this common effect induces a second dependence between them, which can cancel the direct one.

The CIG records which pairs remain associated after conditioning on all other variables in a given time window. \citet{reale2001} used partial correlations to guide the search for an SVAR. \citet{oxley2009} allowed some disagreement with the estimated graph to accommodate sampling uncertainty. We study hard screening. Once the screen discards a pair, the subsequent search cannot restore it.

The conditions for successful screening differ from those for structural recovery. \citet{loh2014} gave conditions that preclude cancellation in the inverse covariance matrix. \citet[Theorems~2 and~3]{ng2021} distinguished the conditions for retaining all true links from those for exact search with the Bayesian information criterion (BIC) in Gaussian directed acyclic graphs. A preference for the sparsest representation can identify a structure even when extra conditional independences hold \citep{raskutti2018}. In their four-variable example two linked variables are independent given one other variable, whereas a CIG conditions on all the others.

Restricting a search to a preliminary graph is common practice \citep{perrier2008}. \citet{nandy2018} showed that greedy equivalence search restricted to the CIG can be inconsistent even when the best structure lies in the restricted space. The failure studied here is different, because the screen removes the true structure itself and no search can then find it. \citet{kuipers2022} let the search space grow beyond the preliminary graph to recover missing links.

For SVARs with fixed parameters, \citet[Proposition~1 and subsequent discussion]{reale2026} established consistency under a sparsest-representation condition when the screen retains all true parents with probability tending to one. \citet{ng2021} characterised the two conditions separately. Three questions remain: how an SVAR can violate the first condition while satisfying the second, how close to cancellation a screen fails, and how to avoid the failure.

This paper addresses these three questions. First, we count the links gained and lost when the contemporaneous order is reversed. This gives an exact criterion for the population CIG to exclude a link from the unique sparsest bivariate representation and shows why two lags are necessary. Second, we derive the threshold at which BIC screening changes from preventing recovery to permitting it, even though the population CIG retains every true link on both sides. We obtain it explicitly for a bivariate model and then show that, on the scale of the partial correlation, the threshold and the limiting probabilities are the same for any fixed number of series and lags. Third, we propose a screen that takes the unknown contemporaneous order into account and needs no condition on the CIG. Simulations with randomly drawn structures then show how often a screen fails when cancellation is not arranged, and how screening compares with a stricter penalty. A macroeconomic example shows that the choice of screen matters in practice.

Section~2 gives the exact criterion and Section~3 studies near cancellation in one bivariate model. Section~4 contains the general threshold and the order-aware screen. Sections~5 and~6 present the simulations and the data example.

\section{When does the CIG omit a structural link?}
Consider a stationary Gaussian SVAR of fixed lag order $p$ with a nonzero contemporaneous effect $\theta$. Assume the process is stable and label the series so that
\begin{equation}
 X_t=\bm{A}^\top \bm{W}_t+\varepsilon_t,\qquad
 Y_t=\theta X_t+\bm{B}^\top \bm{W}_t+\eta_t ,
 \label{general}
\end{equation}
where $\bm{W}_t=(X_{t-1},Y_{t-1},\ldots,X_{t-p},Y_{t-p})^\top$ and $\bm{A},\bm{B}$ are real coefficient vectors. The innovations are independent centred Gaussian white noises with variances $u,v>0$, respectively. We allow either order of the current variables, all lagged predictors and any positive innovation variances.

A structural link connects a current variable to a predictor with a nonzero structural coefficient. We call a representation uniquely sparsest if every other representation of the same conditional law given $\bm{W}_t$ has more links. We screen unordered pairs with at least one current variable. Regress each current variable on the other coordinates of the window $(X_t,Y_t,\bm{W}_t^\top)^\top$. A predictor has zero coefficient in this full regression exactly when its partial correlation with the response is zero. The population CIG links the pairs with nonzero partial correlation, and it omits a structural link when that link's pair is missing. For example, the screen assesses a lagged predictor of $X_t$ after adjusting for $Y_t$, even though $Y_t$ does not appear in the structural equation for $X_t$.

Reversing the order means fitting $Y_t$ first, with the same lagged variables available. Set $\zeta_t=\theta\varepsilon_t+\eta_t$ and $\kappa=\theta u/(\theta^2u+v)$. Substitution in~\eqref{general} and regression of $\varepsilon_t$ on $\zeta_t$ give
\[
 Y_t=\bm{C}^\top \bm{W}_t+\zeta_t,\qquad
 X_t=\kappa Y_t+\bm{D}^\top \bm{W}_t+\xi_t ,
\]
where $\xi_t=\varepsilon_t-\kappa\zeta_t$ and
\[
 \bm{C}=\theta \bm{A}+\bm{B},\qquad \bm{D}=\bm{A}-\kappa \bm{C}=\frac{v\bm{A}-\theta u\bm{B}}{\theta^2u+v}.
\]
The innovations $\xi_t$ and $\zeta_t$ are independent because they are jointly Gaussian with $\operatorname{cov}(\xi_t,\zeta_t)=\theta u-\kappa(\theta^2u+v)=0$. Both orders therefore describe the same process. To distinguish them by sparsity we must count their links.

Each coordinate of $\bm{W}_t$ represents one variable at one lag. Let $s$ count coordinates entering exactly one original equation. Let $c$ count shared coordinates $j$ for which $C_jD_j=0$. These enter both original equations but only one reverse equation. Thus $s$ counts the coordinates that gain a link when the order is reversed, and $c$ those that save one.

\begin{theorem}
If $L$ and $L_R$ denote the numbers of structural links in the original and reverse representations, respectively, then
\[
 L_R-L=s-c.
\]
Furthermore, the original representation is uniquely sparsest and the population CIG omits a structural link if and only if
\[
 s>c \quad\text{and}\quad vA_j=\theta uB_j
 \quad\text{for some }j\text{ with }A_j\ne0 .
\]
\end{theorem}
\begin{proof} Since $\operatorname{cov}(X_t,Y_t\mid \bm{W}_t)=\theta u\ne0$, both orders need a contemporaneous link. Within each order the nonsingular regressions determine all coefficients uniquely. An unused lag coordinate remains unused. A coordinate entering just one original equation enters both reverse equations, adding one link. A shared coordinate loses one link precisely when $C_jD_j=0$, since $C_j$ and $D_j$ cannot both vanish unless $A_j=B_j=0$. Summing gives the stated difference.

The full regression for $Y_t$ retains $\theta$ and $\bm{B}$, so the CIG contains the contemporaneous link and every true lagged link into $Y_t$. The full regression for $X_t$ uses $\bm{D}$. It loses a true lagged link exactly when $A_j\ne0$ and $D_j=0$. Combining this criterion with the link count proves the assertion.
\end{proof}

The coefficient $D_j=A_j-\kappa C_j$ explains the loss. Its first term is the direct effect of the lagged variable on $X_t$. Its second term is the dependence induced by conditioning on $Y_t$, which both variables affect. The two cancel when $vA_j=\theta uB_j$, which requires $A_j$ and $\theta B_j$ to have the same sign. For a shared lag, cancellation in $C_j$ or $D_j$ saves a link in the reverse order. Only cancellation in $D_j$ hides a true link from the screen.

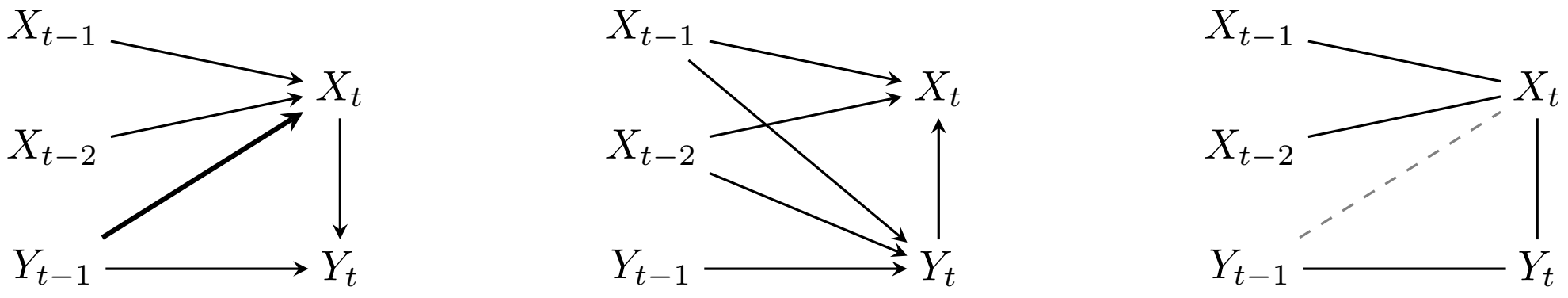
\begin{figure}[htbp]
\centering
\begin{tikzpicture}[>=stealth,semithick,every node/.style={font=\small},v/.style={inner sep=2.5pt}]
\newcommand{\panel}[2]{\node[v](a#1) at (0,2){$X_{t-1}$};\node[v](b#1) at (0,1){$X_{t-2}$};\node[v](c#1) at (0,0){$Y_{t-1}$};\node[v](x#1) at (2.4,1.5){$X_t$};\node[v](y#1) at (2.4,0){$Y_t$};\node at (1.2,-0.9){#2};}
\begin{scope}
\panel{1}{(a) Original order: 5 links}
\draw[->](a1)--(x1);\draw[->](b1)--(x1);\draw[->,very thick](c1)--(x1);\draw[->](x1)--(y1);\draw[->](c1)--(y1);
\end{scope}
\begin{scope}[xshift=5cm]
\panel{2}{(b) Reverse order: 6 links}
\draw[->](a2)--(x2);\draw[->](b2)--(x2);\draw[->](y2)--(x2);\draw[->](a2)--(y2);\draw[->](b2)--(y2);\draw[->](c2)--(y2);
\end{scope}
\begin{scope}[xshift=10cm]
\panel{3}{(c) CIG: 4 of the 5 links}
\draw(a3)--(x3);\draw(b3)--(x3);\draw(x3)--(y3);\draw(c3)--(y3);\draw[dashed,gray](c3)--(x3);
\end{scope}
\end{tikzpicture}
\caption{The example in the proof of Corollary~1. The thick arrow in (a) is a true link, but the corresponding pair has zero partial correlation, so the CIG in (c) omits it (dashed). The original order is still the sparser of the two. The variable $Y_{t-2}$ has no links with the current variables and is not shown, nor are pairs of lagged variables.}\label{example}
\end{figure}

\begin{corollary}
In the bivariate model~\eqref{general}, two is the smallest lag order for which the population CIG can omit a structural link from the unique sparsest representation.
\end{corollary}
\begin{proof} By Theorem~1, a lost link requires $c\geq1$, and unique sparsity requires $s>c$. The coordinates counted by $s$ and $c$ are disjoint. Hence $2p\geq s+c\geq3$, so $p\geq2$.

To attain the bound, take $p=2$, $\theta=u=v=1$, $\bm{A}=(a,a,a,0)^\top$ and $\bm{B}=(0,a,0,0)^\top$ with $0<a<1/4$. The reduced lag matrices are nonnegative and their sum has maximum row sum $4a<1$, ensuring stability. The two lags of $X_t$ enter only the first equation, while the shared lag $Y_{t-1}$ has $D_2=0$. Thus $s=2>c=1$, and Theorem~1 gives both unique sparsity and loss of the link from $Y_{t-1}$ to $X_t$. Figure~\ref{example} shows the two orders and the CIG.
\end{proof}

\section{Exact and near cancellation}
Theorem~1 concerns exact cancellation. We now ask what happens close to it, using one model in which the distance from cancellation can be controlled. We vary the coefficient of $Y_{t-1}$ in the second equation of the example in Corollary~1 while holding its direct effect on $X_t$ fixed. Write $H_t=X_{t-1}+X_{t-2}$ and let $\varepsilon_t,\eta_t$ be independent standard Gaussian white noises. The model is
\begin{equation}
 X_t=a(H_t+Y_{t-1})+\varepsilon_t,\qquad
 Y_t=X_t+bY_{t-1}+\eta_t .
 \label{model}
\end{equation}
Assume $0<a<1/4$ and $b>0$ with $3a+b<1$. The reduced lag matrices are nonnegative and their sum has maximum row sum $3a+b$. Hence the lag polynomial is invertible throughout the closed unit disc.

The coefficient that the screen tests depends on both $a$ and $b$. Let $\mathcal F_{t-1}$ denote the history of both series through time $t-1$. In the reverse ordering,
\[
 \mathrm{E}(X_t\mid Y_t,\mathcal F_{t-1})=\tfrac12\{Y_t+aH_t+(a-b)Y_{t-1}\}.
\]
Thus $Y_{t-1}$ has coefficient $a$ in the structural equation for $X_t$ but coefficient $(a-b)/2$ when we also condition on $Y_t$. At $b=a$ the population CIG loses the link $e=\{X_t,Y_{t-1}\}$. The original order needs five links throughout. The reverse order needs six at $b=a$ and seven otherwise. The original order therefore remains uniquely sparsest even at cancellation.

The current variables can be unlinked or joined in either direction. Combining these three possibilities with all subsets of the eight potential lagged links gives $3\times 2^8=768$ distinct structures. Using $N=n-2>6$ overlapping windows from a series of length $n$, we fit each candidate structure $G$ with intercepts and minimise
\[
 \bic(G)=N\log\{\widehat\sigma_X^2(G)\widehat\sigma_Y^2(G)\}+|G|\log N,
\]
where each variance is the residual sum of squares divided by $N$ and $|G|$ counts links \citep{schwarz1978}. We omit terms common to all structures. Recovery means that every minimiser has the five links in~\eqref{model}, with $X_t$ preceding $Y_t$.

Write $R$ for unrestricted recovery, $R_E$ for recovery after screening with the set of permitted pairs $E$, and $K_E$ for the event that $E$ contains every true link. Exact minimisation gives
\begin{equation}
 R\cap K_E\subseteq R_E\subseteq K_E . \tag{$\ast$}\label{incl}
\end{equation}
On $R\cap K_E$ the restricted minimum equals the unrestricted one, so every restricted minimiser is correct. If a true link is missing, recovery is impossible. Thus $\Pr(R)\to1$ implies $\Pr(R_E)-\Pr(K_E)\to0$ even for a screen based on the same data. The condition $\Pr(K_E)\to1$ is analogous to sure screening \citep{fan2008}.

\medskip\noindent\textbf{Two screening rules.} We compare two rules that estimate the CIG from the full regressions. We call them CIG screens. For each pair let $\widehat\rho$ denote its sample partial correlation given the other four variables in the six-variable window. The regression statistic, with $\nu$ residual degrees of freedom, is
\[
 T=\sqrt{\nu}\,\widehat\rho/\sqrt{1-\widehat\rho^2},\qquad \nu=N-6 .
\]
The fixed-level screen retains the pair when $|T|$ exceeds the $1-\alpha/2$ quantile of Student's $t$ distribution with $\nu$ degrees of freedom, for $0<\alpha<1$. This is a nominal cutoff because the windows overlap \citep{reale2002}.

The BIC screen retains a pair when $|T|>\sqrt{\log N}$. To motivate this rule, compare the full regression with the regression obtained by deleting a single predictor. The ratio of reduced to full residual sums of squares is $1+T^2/\nu$. BIC favours the full regression when $N\log(1+T^2/\nu)>\log N$. The resulting cutoff for $|T|$ differs from $\sqrt{\log N}$ by a quantity tending to zero.

The screen and the unrestricted search respond to different signals near cancellation. Within the true order, removing $e$ worsens the fit by an amount governed by $a$, which is fixed. The screen sees only the coefficient $(a-b)/2$, which can be arbitrarily small. The next theorem lets $b$ approach $a$ at the rate at which the statistic for $e$ and the BIC cutoff are of the same order. The parameter $h$ measures the distance from exact cancellation.

\begin{theorem}
Fix $a$ as above. For fixed real $h$, let $b=b_N=a+h\sqrt{\log N/N}$ for all sufficiently large $N$ and set $h_0=\sqrt{2+4a^2}$. For $0<|h|<h_0$, the population CIG retains every true link, yet the limiting recovery probabilities under exact BIC minimisation satisfy
\[
 \Pr(R)\to 1,\qquad
 \Pr(R_{E_{\mathrm{BIC}}})\to 0,\qquad
 \Pr(R_{E_{\alpha}})\to 1,
\]
where $E_{\mathrm{BIC}}$ is the BIC screen and $E_\alpha$ is the fixed-level screen. Table~\ref{limits} gives the limits for all $h$.
\end{theorem}
\begin{table}[htbp]
\centering
\caption{Limiting recovery probabilities in model~\eqref{model} with $b_N=a+h\sqrt{\log N/N}$. The case $h=0$ is exact cancellation.}\label{limits}
\smallskip
\begin{tabular}{@{}lcccc@{}}
\toprule
Screen & $h=0$ & $0<|h|<h_0$ & $|h|=h_0$ & $|h|>h_0$\\
\midrule
None & 1&1&1&1\\
Population CIG & 0&1&1&1\\
Fixed-level screen & $\alpha$&1&1&1\\
BIC screen &0&0&$1/2$&1\\
\bottomrule
\end{tabular}
\end{table}

\begin{proof}
\textbf{Unrestricted recovery.}
We first compare the two orders when each equation includes all four lagged predictors and the second equation also includes the first current variable. Let $\bm{S}$ be the covariance matrix of the residuals after regressing each current variable on all four lagged predictors. With $X_t$ first, the product of the two residual variances is
\[
 S_{XX}\bigl(S_{YY}-S_{XY}^2/S_{XX}\bigr)=\det \bm{S} .
\]
Reversing the order leaves this product unchanged. The identity holds both in the population and in the sample.

At $b=a$ the true structure is uniquely sparsest by Theorem~1. Any competitor with at most five links must omit a nonzero coefficient in its order. This strictly increases one residual variance without reducing the other. The resulting gap in the population sum of log variances stays positive along $b_N$ by continuity and finiteness of the candidate set.

Stability gives uniformly geometric covariance decay near $b=a$. By the Gaussian fourth-moment formula the variance of each sample second moment is bounded by a constant times $1/N$. The window covariance is nonsingular, so the sample covariance, fitted coefficients and residual variances all have errors of order $N^{-1/2}$ in probability. The penalty per observation tends to zero, so BIC rejects these competitors with probability tending to one.

For larger models the complete regressions bound the possible improvement in fit. Completing the true order adds only predictors with zero population coefficients. After regressing the added predictors on the original parents and intercept, the reduction in residual variance equals the sample variance of their fitted contribution. The estimated coefficients are of order $N^{-1/2}$ in probability, so the reduction is of order $1/N$ in probability. By the determinant identity, even the best larger model can improve the fit term of BIC by only a quantity bounded in probability. Its extra penalty is at least $\log N$. Hence $\Pr(R)\to1$.

\medskip\noindent\textbf{Screening the lagged link.} Only $e$ can disappear near cancellation. The coefficients in $\bm{D}$ for $X_{t-1}$ and $X_{t-2}$ equal $a/2$, the nonzero entry of $\bm{B}$ is $b$, and $\theta=1$. Hence the other four partial correlations stay bounded away from zero. Both sample screens retain these links with probability tending to one.

To study the statistic $T_e$ for the remaining pair, write $b=b_N$. In the full regression for $X_t$, the error is $u_t=(\varepsilon_t-\eta_t)/2$ and the coefficient of $Y_{t-1}$ is $(a-b)/2$. To isolate this coefficient, regress $Y_{t-1}$ on the controls $Y_t,X_{t-1},X_{t-2},Y_{t-2}$. Before adding $Y_t$, the residual is $\eta_{t-1}$. Regressing $Y_t$ on those three lagged predictors gives the residual $(a+b)\eta_{t-1}+\varepsilon_t+\eta_t$. Projecting the first residual on the second gives the final residual
\[
 v_t=\frac{2\eta_{t-1}-(a+b)(\varepsilon_t+\eta_t)}{2+(a+b)^2},
 \qquad V_b=\operatorname{var}(v_t)=\frac{2}{2+(a+b)^2}.
\]
The overlapping windows require care in deriving the variance of $T_e$. The Gaussian difference $\varepsilon_t-\eta_t$ is independent of the joint vector consisting of $\varepsilon_t+\eta_t$ and the past. Hence $v_tu_t$ has conditional mean zero given $\mathcal F_{t-1}$, with
\[
 \operatorname{var}(v_tu_t\mid\mathcal F_{t-1})
 =\frac{2\eta_{t-1}^2+(a+b)^2}{\{2+(a+b)^2\}^2}.
\]
The average conditional variance differs from $V_b/2$ by a term tending to zero in probability, since the average of $\eta_{t-1}^2$ tends to one. Uniformly bounded fourth moments give the conditional Lindeberg condition. The martingale central limit theorem \citep[Theorem~4]{lalley2014} thus gives a standard normal limit for $\sum_t v_tu_t/\sqrt{NV_b/2}$, summing over the $N$ windows.

To relate this limit to $T_e$, we use the usual regression standard error. Let $\widehat v_t$ be the sample counterpart of $v_t$, $\widehat\beta$ the estimated coefficient of $Y_{t-1}$, and $\widehat\sigma_u^2$ the full residual sum of squares for $X_t$ divided by $\nu$. Least squares gives
\[
 \widehat\beta-\frac{a-b}{2}
 =\frac{\sum_t\widehat v_t u_t}{\sum_t\widehat v_t^2},
 \qquad T_e=\frac{\widehat\beta\sqrt{\sum_t\widehat v_t^2}}{\widehat\sigma_u}.
\]
Replacing $\widehat v_t$ by $v_t$ in the numerator of the first identity changes the sum by a quantity bounded in probability. Indeed, the projection coefficient errors and the sample averages of each control times $u_t$ are both of order $N^{-1/2}$ in probability. Also, $N^{-1}\sum_t\widehat v_t^2$ and $\widehat\sigma_u^2$ estimate $V_b$ and $1/2$ at that rate. The error in the centring term is therefore of order $|a-b_N|$ in probability and vanishes.

Combining these estimates gives
\begin{equation}
 T_e-\frac{\sqrt N(a-b_N)}{\sqrt{2+(a+b_N)^2}}
 \ \xrightarrow{\ \mathrm{d}\ }\ \mathrm{N}(0,1).
 \label{law}
\end{equation}

The centring term in~\eqref{law} differs from $-(h/h_0)\sqrt{\log N}$ by a term of order $(\log N)/\sqrt N$, which tends to zero. At $h=0$ the fixed-level test retains $e$ with limiting probability $\alpha$ and the BIC screen loses it with probability tending to one. At $h\ne0$ the population CIG contains $e$ and the fixed-level test retains it with probability tending to one.

For the BIC screen, the magnitude of the centring term lies below the cutoff by a diverging amount if $|h|<h_0$ and above it by a diverging amount if $|h|>h_0$. At equality the centring term approaches one of the two signed cutoffs, so one tail has limiting probability $1/2$ and the other has limit zero. The inclusions~\eqref{incl} now give Table~\ref{limits}.
\end{proof}

The BIC screen fails on a whole interval around cancellation because its cutoff grows with $N$. The cutoff of the fixed-level screen stays bounded, so on this scale that screen fails only at cancellation itself. The transition around each boundary in Table~\ref{limits} occurs on the $N^{-1/2}$ scale.

\begin{corollary}
In model~\eqref{model}, fix $0<a<1/4$, $z\in\{-1,1\}$ and $d\in\mathbb R$. If
\[
 b_N=a+z\{h_0\sqrt{\log N}+d\}/\sqrt N ,
 \qquad\text{then}\qquad
 \Pr(R_{E_{\mathrm{BIC}}})\longrightarrow\Phi(d/h_0),
\]
where $\Phi$ is the standard normal distribution function.
\end{corollary}

\begin{proof}
The proof of~\eqref{law} applies to this sequence. The absolute centring term minus $\sqrt{\log N}$ tends to $d/h_0$. The opposite tail has vanishing probability. The other four links survive and unrestricted recovery holds with probability tending to one, giving the result.
\end{proof}

\section{A general threshold and an order-aware screen}
\subsection{The threshold on the partial correlation scale}
The threshold $h_0$ belongs to model~\eqref{model}. We now show that it is one instance of a general rule. The reason is simple. When a partial correlation $\rho$ is small, its statistic is approximately normal with mean $\sqrt N\rho$ and variance one, whatever the model, and the BIC screen compares it with $\sqrt{\log N}$.

Consider $k$ current variables, let $\bm{W}_t$ contain their first $p$ lags and keep $k$ and $p$ fixed. An SVAR graph orders the current variables and lets links into each of them come from $\bm{W}_t$ and from current variables earlier in the order. The innovations are independent Gaussian white noises with positive variances. 

Two graphs are equivalent if they represent the same set of conditional laws given $\bm{W}_t$. Once all lagged variables are joined to one another this is Markov equivalence, so equivalent graphs link the same pairs \citep{verma1990}. Recovery now means that every minimiser of BIC is equivalent to the true graph $G$. The partial correlation of a pair is taken given all other variables in the window, which has $q=k(p+1)$ coordinates, and $\nu=N-q$.

Suppose the parameters $\phi_N$ of $G$ converge to $\phi_0$. Condition (S) requires three things at $\phi_0$:
\begin{enumerate}
\item[(i)] the process is stable;
\item[(ii)] every link of $G$ has a nonzero coefficient;
\item[(iii)] every SVAR graph that represents the conditional law has at least as many links as $G$, with equality only if it is equivalent to $G$.
\end{enumerate}
The third part is the sparsest-representation condition. Condition (S) allows zero partial correlations between linked variables.

\begin{theorem}
Under condition \textup{(S)}, unrestricted recovery has probability tending to one along $\phi_N$. Suppose also that one link $e$ of $G$ has partial correlation $\rho_N\to0$, that every other link of $G$ has a nonzero partial correlation at $\phi_0$, and that
\[
 \sqrt N\,|\rho_N|-\sqrt{\log N}\to d\in[-\infty,\infty].
\]
The probability of recovery after BIC screening then tends to $\Phi(d)$, with $\Phi(-\infty)=0$ and $\Phi(\infty)=1$.
\end{theorem}
\begin{proof}
A graph that is not equivalent to $G$ and has at most $|G|$ links cannot represent the law at $\phi_0$. Its population sum of log residual variances exceeds that of $G$ by an amount that stays positive along $\phi_N$, because the sum is continuous in the window covariance and there are finitely many graphs. A graph with more links fits no better than a complete graph. Every complete graph has the same product of residual variances, namely the determinant of the residual covariance matrix given $\bm{W}_t$. Completing $G$ adds only predictors with zero coefficients, so it improves the fit term of BIC by a quantity bounded in probability, whereas the extra penalty is at least $\log N$. The first claim follows as in the proof of Theorem~2.

For the second claim, take a current variable in $e$ as the response of the full regression. Its error $u_t$ is a linear combination of the current innovations and is independent of both the past and the other current variables. The residual $v_t$ from regressing the other variable in $e$ on the remaining regressors is a linear function of the past and of those other current variables. Hence $v_tu_t$ has conditional mean zero given the past and conditional variance $\operatorname{var}(u_t)\,\mathrm{E}(v_t^2\mid\mathcal F_{t-1})$, whose average converges in probability to $\operatorname{var}(u_t)\operatorname{var}(v_t)$. The argument leading to~\eqref{law} now gives
\[
 T_e-\sqrt N\,\rho_N/\sqrt{1-\rho_N^2}\ \xrightarrow{\ \mathrm{d}\ }\ \mathrm{N}(0,1).
\]
If $d$ is finite, the centring term differs from $\sqrt N\rho_N$ by a term of order $\sqrt N|\rho_N|^3$, which tends to zero. The probability that $|T_e|>\sqrt{\log N}$ therefore tends to $\Phi(d)$, since the opposite tail vanishes. If $d=\pm\infty$, the distance between the absolute centring term and the cutoff diverges with the corresponding sign. All other links survive with probability tending to one. Equivalent graphs link the same pairs, so the inclusions~\eqref{incl} continue to hold and complete the proof.
\end{proof}

The threshold is thus $|\rho_N|=\sqrt{\log N/N}$ whatever the model. It equals 0.163 for $N=200$, 0.062 for $N=2{,}000$ and 0.030 for $N=10{,}000$. In model~\eqref{model} the partial correlation of $e$ is asymptotically $(a-b_N)/h_0$, which recovers Corollary~2. The same proof applies to any cutoff $c_N\to\infty$ with $c_N/N^{1/3}\to0$ when $c_N$ replaces $\sqrt{\log N}$. More generally, any cutoff with $c_N\to\infty$ and $c_N/\sqrt N\to0$ has a range of partial correlations in which it discards a true link with probability tending to one, although the unrestricted search succeeds.

The limit $\Phi(d)$ has the same form as the probability that a hard-thresholding estimator of a normal mean is nonzero when the mean moves with the sample size \citep[Proposition~1]{potscher2009}. Theorem~3 shows that it carries over to partial correlations computed from the overlapping windows of a vector autoregression, and that it gives the probability of recovering the whole structure.

The two-lag requirement in Corollary~1 is special to two series.

\begin{corollary}
With three series, one is the smallest lag order for which the population CIG can omit a link of the unique sparsest SVAR graph.
\end{corollary}
\begin{proof}
Without lags, suppose the CIG omits a link of the sparsest graph between two variables. Their partial correlation given the third is zero, so a graph with at most two links represents the law and the sparsest graph has at most two links. A graph with at most two links, one of which joins the pair, gives that pair a nonzero partial correlation given the third variable. This is a contradiction.

With one lag, let $0<a<1/4$ and $0<|r|<1$ and consider
\begin{equation}
 X_t=a(X_{t-1}+Z_{t-1}+Y_{t-1})+\varepsilon_t,\quad
 Y_t=X_t+bY_{t-1}+\eta_t,\quad
 Z_t=rZ_{t-1}+\omega_t ,
 \label{three}
\end{equation}
with $b=a$ and independent standard Gaussian white noises. Stability follows because $Z_t$ is a stable autoregression and the remaining block has maximum row sum $3a<1$. Given $\bm{W}_t$, the variable $Z_t$ is independent of $(X_t,Y_t)$, so in every order its only link is to $Z_{t-1}$. The other links are those of a bivariate system in which $X_{t-1}$ and $Z_{t-1}$ enter one equation and $Y_{t-1}$ is shared. The count in Theorem~1 uses only the regressions on $\bm{W}_t$ and gives $s=2>c=1$. The order with $X_t$ before $Y_t$ is therefore uniquely sparsest, and the CIG omits the link from $Y_{t-1}$ to $X_t$.
\end{proof}

\subsection{An order-aware screen}
The failure arises because the full regression conditions on every other current variable, including those that come later in the true order. The true order is unknown, but when $k$ is small we can try every set of current variables that might come earlier. The order-aware screen has three steps.
\begin{enumerate}
\item For each current variable $i$ and each subset $P$ of the other current variables, regress $i$ on $P$ and $\bm{W}_t$, and compute the usual $t$ statistic $T$ of each predictor.
\item Retain a pair if $|T|>\sqrt{\log N}$ in at least one regression in which one member is the response and the other a predictor.
\item Minimise BIC over the structures that use only retained pairs.
\end{enumerate}
The first step takes $k2^{k-1}$ regressions. With two series it adds to the two full regressions only the two regressions on the lagged variables.

The rule for combining the regressions matters. Constraint-based methods such as that of \citet{runge2020} delete a pair as soon as one test accepts independence, and their guarantees rest on faithfulness. \citet{shojaie2024} study graphs with a known partial order. Like us, they regress with and without the other variables of the later group, but they keep a link only if both regressions support it, again under a faithfulness condition. At exact cancellation in model~\eqref{model} that rule drops $e$. The order-aware screen deletes a pair only when every regression does.

\begin{theorem}
Under condition \textup{(S)}, the order-aware screen retains every link of $G$ and the subsequent search recovers $G$ up to equivalence, both with probability tending to one along $\phi_N$. This holds whether or not some linked pairs have zero or vanishing partial correlations.
\end{theorem}
\begin{proof}
Consider a link of $G$ into the current variable $i$ and let $P$ contain the current variables that precede $i$ in an order compatible with $G$. In the regression of $i$ on $P$ and $\bm{W}_t$ the population coefficients are the structural ones, because the innovation of $i$ is independent of all these predictors. The coefficient of the link is nonzero at $\phi_0$, so the corresponding $|T|$ grows at rate $\sqrt N$ and exceeds the cutoff with probability tending to one. There are finitely many links. Unrestricted recovery has probability tending to one by Theorem~3, and the inclusions~\eqref{incl} give the result.
\end{proof}

The order-aware screen therefore needs no condition beyond the one that makes unrestricted search consistent. The price is a larger search. The screening regressions themselves add little, because an exact search over all orders already considers each of the $k2^{k-1}$ combinations of a response and a set $P$, each with many sets of lagged variables. At fixed parameters the screen converges to the set of pairs linked in at least one order, since every other pair has a zero coefficient in every regression. In model~\eqref{model} this leaves $3\times2^6=192$ of the 768 structures, compared with 48 when the CIG is used with $b\ne a$. The regressions along a given order are those that define the graph for that order in the sparsest permutation approach of \citet{raskutti2018}. We use them only to decide which pairs to keep, and BIC then compares whole structures.

\section{Simulations}
\subsection{Fixed gaps near cancellation}
To measure the extent of recovery loss at each sample size, we held the gaps $b-a$ fixed. For each setting we generated 1,000 independent samples from~\eqref{model}, starting with two independent standard Gaussian vectors. All three searches used the same $N$ windows, starting with responses at time 201 and lags at times 200 and 199. We included intercepts and required the true structure to be admissible and score strictly below every admissible competitor. Each proportion has Monte Carlo standard error at most 0.016.
\begin{table}[htbp]
\centering
\caption{Proportion of 1,000 samples from model~\eqref{model} in which the search recovered the true structure without screening (None), after the fixed-level screen with $\alpha=0.05$ (Fixed) and after the BIC screen (BIC). The gap $b-a$ is zero at exact cancellation.}\label{sim}
\smallskip
\begin{tabular*}{.97\linewidth}{@{\extracolsep{\fill}}cc rrr rrr@{}}
\toprule
& & \multicolumn{3}{c}{$N=2{,}000$}&\multicolumn{3}{c}{$N=10{,}000$}\\
\cmidrule(lr){3-5}\cmidrule(lr){6-8}
$a$&$b-a$& None & Fixed & BIC & None & Fixed & BIC\\
\midrule
0.10&0.00&0.392&0.004&0.000&0.987&0.057&0.000\\
&0.03&0.373&0.049&0.004&0.988&0.553&0.172\\
&0.06&0.386&0.163&0.029&0.989&0.971&0.840\\
&0.09&0.443&0.205&0.035&0.995&0.996&0.945\\
\addlinespace
0.15&0.00&0.913&0.035&0.000&0.987&0.052&0.004\\
&0.03&0.904&0.138&0.021&0.990&0.532&0.153\\
&0.06&0.903&0.402&0.112&0.993&0.980&0.866\\
&0.09&0.920&0.679&0.308&0.990&0.990&0.997\\
\bottomrule
\end{tabular*}
\end{table}

By Theorem~2 the BIC screen should begin to succeed at a gap of about $h_0\sqrt{\log N/N}$. For both values of $a$ this is about 0.09 at $N=2{,}000$ and 0.04 at $N=10{,}000$. The sharp rise between gaps of 0.03 and 0.06 at the larger sample size agrees with this (Table~\ref{sim}).

At $N=10{,}000$, $a=0.10$ and $b=0.13$, the population CIG contained all five structural links. Unrestricted BIC recovered the structure in 98.8\% of samples. The fixed-level screen with $\alpha=0.05$ and the BIC screen reduced the mean number of admissible structures from 768 to 46.3 and 28.0, respectively. They retained all five links in 55.8\% and 17.3\% of samples, with recovery rates of 55.3\% and 17.2\%. Thus, once all five links survived, the search almost always succeeded. At $b=0.16$ the screened recovery rates rose to 97.1\% and 84.0\%.

At $N=2{,}000$, other links also mattered. With $a=0.10$ and $b-a=0.06$, the BIC screen retained $e$ in 17.3\% of samples and all five links in only 3.8\%. Raising $a$ to 0.15 at the same gap increased unrestricted recovery from 38.6\% to 90.3\% and recovery after BIC screening from 2.9\% to 11.2\%. The coefficient of $Y_{t-1}$ in the full regression for $X_t$ remained $-0.03$.

\subsection{The general threshold}
To check Theorem~3 we set $a=0.2$ in models~\eqref{model} and~\eqref{three}, with $r=0.5$, and chose $b>a$ so that $\sqrt N|\rho_N|=\sqrt{\log N}+d$ exactly. Table~\ref{univ} shows that recovery after BIC screening was close to $\Phi(d)$ for both models.
\begin{table}[htbp]
\centering
\caption{Proportion of samples in which the search recovered the true structure after BIC screening when $\sqrt N|\rho_N|=\sqrt{\log N}+d$. There were 10,000 samples for $N=10{,}000$ and 4,000 for $N=100{,}000$. Monte Carlo standard errors are at most 0.005 and 0.008.}\label{univ}
\smallskip
\begin{tabular}{@{}rccccc@{}}
\toprule
&&\multicolumn{2}{c}{Two series, two lags}&\multicolumn{2}{c}{Three series, one lag}\\
\cmidrule(lr){3-4}\cmidrule(lr){5-6}
$d$&$\Phi(d)$&$N=10{,}000$&$N=100{,}000$&$N=10{,}000$&$N=100{,}000$\\
\midrule
$-1$&0.159&0.152&0.144&0.145&0.162\\
0&0.500&0.489&0.486&0.494&0.484\\
1&0.841&0.839&0.837&0.836&0.841\\
\bottomrule
\end{tabular}
\end{table}

\subsection{The order-aware screen}
Table~\ref{order} compares the two screens on 10,000 new samples per setting. The order-aware screen recovered the structure about as often as the unrestricted search, or slightly more often, at every gap in the table, including exact cancellation, where BIC screening almost always failed. At $N=10{,}000$ it reduced the mean number of admissible structures from 768 to 194 with two series and from 12,800 to 396 with three.
\begin{table}[htbp]
\centering
\caption{Proportion of samples in which the search recovered the true structure without screening, after BIC screening and after order-aware screening, with $a=0.15$ and, for three series, $r=0.5$. Monte Carlo standard errors are at most 0.005.}\label{order}
\smallskip
\begin{tabular}{@{}cc ccc ccc@{}}
\toprule
& & \multicolumn{3}{c}{$N=2{,}000$}&\multicolumn{3}{c}{$N=10{,}000$}\\
\cmidrule(lr){3-5}\cmidrule(lr){6-8}
Series&$b-a$& None & BIC & Order & None & BIC & Order\\
\midrule
2&0.00&0.902&0.001&0.898&0.989&0.002&0.991\\
&0.03&0.902&0.018&0.897&0.991&0.162&0.993\\
&0.06&0.891&0.110&0.892&0.991&0.853&0.993\\
&0.09&0.908&0.298&0.905&0.992&0.997&0.993\\
\addlinespace
3&0.00&0.901&0.003&0.916&0.982&0.002&0.988\\
&0.03&0.900&0.029&0.913&0.981&0.180&0.988\\
&0.06&0.897&0.177&0.911&0.983&0.890&0.990\\
&0.09&0.894&0.469&0.907&0.984&0.994&0.991\\
\bottomrule
\end{tabular}
\end{table}

The advantage of the order-aware screen does not remove the difficulty of weak links. With two series, $a=0.10$ and $N=2{,}000$, it recovered the structure in 30\% to 33\% of 10,000 samples, compared with 38\% to 43\% for the unrestricted search and at most 5\% after BIC screening.

\subsection{Larger systems}\label{larger}
The settings so far were chosen to be near cancellation and had at most three series. To see how the screens behave without that choice, we drew structures at random for three to six series with two lags. \citet{reale2026} studied larger systems, with up to 50 series. They search without a screen by default and, with 50 series, the extended BIC without a screen made fewer errors than the BIC after a lasso screen. Here the search is exact, so any loss is due to the screen or the penalty and not to the search.

Each series had its own first lag as a predictor. Each pair of current variables was linked with probability 0.4, in a random order, and every other lagged link was present with probability 0.15. The nonzero coefficients had random signs and magnitudes uniform on $[0.2,0.6]$, the innovations had unit variance, and we redrew any model whose companion matrix had spectral radius 0.95 or more. We drew a new model for each of the 10,000 samples per setting and used the same exact search, by branch and bound over the lagged variables, for every method. Recovery is up to equivalence, as in Section~4.
\begin{table}[htbp]
\centering
\caption{Recovery in systems with randomly drawn structures and two lags. Columns 3 to 7 give the proportion of 10,000 samples in which the search recovered the true structure up to equivalence, without screening (None), after BIC screening and after order-aware screening (Order). The extended BIC changes only the search. The screens still use the cutoff $\sqrt{\log N}$. The last two columns give the mean number of pairs kept, out of 21, 38, 60 and 87 pairs for three to six series. Monte Carlo standard errors of the proportions are at most 0.005.}\label{systems}
\smallskip
\begin{tabular}{@{}cr ccc cc rr@{}}
\toprule
&&\multicolumn{3}{c}{Search with BIC}&\multicolumn{2}{c}{Search with extended BIC}&\multicolumn{2}{c}{Pairs kept}\\
\cmidrule(lr){3-5}\cmidrule(lr){6-7}\cmidrule(lr){8-9}
Series&$N$&None&BIC&Order&None&Order&BIC&Order\\
\midrule
3&200&0.545&0.510&0.565&0.607&0.596&6.8&8.0\\
&1{,}000&0.861&0.887&0.899&0.943&0.951&7.8&9.4\\
&5{,}000&0.944&0.955&0.961&0.980&0.983&8.0&10.1\\
\addlinespace
4&200&0.367&0.295&0.397&0.471&0.448&11.4&14.6\\
&1{,}000&0.767&0.794&0.834&0.922&0.935&13.6&18.1\\
&5{,}000&0.899&0.912&0.931&0.967&0.974&14.3&20.0\\
\addlinespace
5&200&0.225&0.142&0.259&0.366&0.333&17.2&24.2\\
&1{,}000&0.667&0.689&0.752&0.897&0.912&21.2&30.7\\
&5{,}000&0.850&0.855&0.890&0.961&0.968&22.8&35.1\\
\addlinespace
6&200&0.125&0.052&0.148&0.283&0.243&24.3&37.8\\
&1{,}000&0.559&0.565&0.656&0.874&0.894&30.8&48.2\\
&5{,}000&0.788&0.783&0.838&0.944&0.955&33.8&56.2\\
\bottomrule
\end{tabular}
\end{table}

Near cancellation arose without being arranged. With six series and $N=5{,}000$, at least one true link had a partial correlation below $\sqrt{\log N/N}$ in 14\% of the models, and the BIC screen lost a true link in 14\% of the samples. At $N=1{,}000$ it lost one in 30\%. The order-aware screen lost a link in fewer than 0.1\% of the samples at both sample sizes. At $N=200$ the BIC screen lost a link in 90\% of the samples and the order-aware screen in 42\%, because in samples of that size some links are too weak to pass in any regression.

With the BIC search, the order-aware screen gave higher recovery than no screen in all twelve settings (Table~\ref{systems}). It cannot restore a link, so the gain comes from false links that it removes before the search. This is consistent with the finding of \citet{reale2026} that the BIC penalty is too light when there are many candidate links. We therefore repeated the search with an extended BIC \citep{chen2008} whose penalty per link is $\log N+\log(q-1)$, where $q-1$ is the number of candidate predictors of each current variable. This is the form in \citet{reale2026} with their default $\gamma=1/2$. Since the additional term is constant, Theorems~3 and~4 still apply. Without any screen, this search recovered the structure more often than the order-aware screen with BIC in every setting. Adding the order-aware screen to it raised recovery by at most 0.02 for $N\ge1{,}000$ and reduced it by 0.01 to 0.04 at $N=200$. The screen therefore protects true links, but it is not the best way to avoid false ones.

The fixed-level screen with $\alpha=0.05$, not shown in the table, gave lower recovery than no screen in every setting. It was better than the BIC screen at $N=200$ and worse at the larger sample sizes.

The saving in time was modest. With six series and $N=1{,}000$ the unrestricted search took about 1.2 milliseconds per sample on one processor core, against 0.5 for the order-aware screen and its search together. With twelve series the times were 3.1 and 1.1 seconds, and BIC screening with its search took less than 0.01 seconds.

\section{An example with United States data}
We examined the quarterly United States macroeconomic data for 1959 to 2009 supplied with the statsmodels library \citep{seabold2010}. We took 100 times the log differences of real gross domestic product (GDP), consumption, investment, government spending, disposable income, the consumer price index and the money stock M1, and first differences of the Treasury bill rate and the unemployment rate. We fitted each of the 36 pairs with two lags, which gives $N=200$, and searched all 768 structures with and without screening. The true structures are unknown, so we ask only whether a screen excluded a link that the unrestricted search selected.

The clearest case is GDP growth $X_t$ and investment growth $Y_t$. Unrestricted BIC selected two links, from $X_{t-1}$ to $X_t$ and from $X_t$ to $Y_t$. In the regression of $X_t$ on the lagged variables alone, $X_{t-1}$ had coefficient 0.41 and $T=3.59$, well above the cutoff $\sqrt{\log 200}=2.30$. When $Y_t$ was added, as the CIG requires, the coefficient fell to 0.04 and $T$ to 0.59. BIC screening therefore removed the dependence of GDP growth on its own past. The best remaining structure had only the contemporaneous link, and its BIC was 16.1 higher. The order-aware screen kept the link and led to the same structure as the unrestricted search. BIC screening also removed this link when we used one, three or four lags, with BIC between 14.3 and 17.6 higher, whereas order-aware screening changed nothing.

This pair is not isolated. With two lags, BIC screening excluded at least one selected link in 11 of the 36 pairs and order-aware screening did so in six (Table~\ref{pairs}). For most of the 11 pairs the increase in BIC was below 3, so the data distinguished only weakly between the structures. The increase exceeded 10 for two pairs after BIC screening and for none after order-aware screening. The order-aware screen lost links in fewer pairs at every lag order, although its relative advantage was smaller with three and four lags. The pairs share series and are not independent, so these counts are descriptive. Theorem~4 is asymptotic, and in a sample of this size the order-aware screen can also lose weak links.
\begin{table}[htbp]
\centering
\caption{Pairs, out of 36, in which a screen excluded at least one link selected by the unrestricted search, and the largest resulting increase in BIC.}\label{pairs}
\begin{tabular}{@{}ccccc@{}}
\toprule
&\multicolumn{2}{c}{Pairs losing a link}&\multicolumn{2}{c}{Largest increase in BIC}\\
\cmidrule(lr){2-3}\cmidrule(lr){4-5}
Lags&BIC screen&Order-aware&BIC screen&Order-aware\\
\midrule
1&2&0&14.3&0.0\\
2&11&6&16.8&3.8\\
3&22&17&16.0&6.1\\
4&18&13&17.6&5.9\\
\bottomrule
\end{tabular}
\end{table}

These findings do not depend on using BIC for the search. When we repeated the analysis with the extended BIC of Section~\ref{larger}, the unrestricted search again selected the link from $X_{t-1}$ to $X_t$ for GDP and investment growth at every lag order. BIC screening removed it and the order-aware screen kept it. With two lags, the number of pairs losing a link fell from 11 to five after BIC screening and from six to one after order-aware screening.

\section{Discussion}
When an exact unrestricted search is feasible, we recommend using it without a screen, in agreement with \citet{reale2026}. In our simulations this was the case for up to twelve series with two lags, and a stricter penalty controlled false links better than screening did. When an exact search is not feasible, the alternatives are a local search without a screen, as in that paper, and a screen that reduces the search. Of the screens studied here we recommend the order-aware one, since it removes the condition on partial correlations. Its $k2^{k-1}$ regressions limit it to moderate $k$. When only a CIG screen is feasible, a fixed-level test is safer than the BIC cutoff near cancellation, although in the random systems it did worse than the BIC cutoff at the larger sample sizes.

Consistent estimation of the CIG is neither sufficient nor necessary for consistent structural recovery. It is not sufficient because, at $b=a$ in model~\eqref{model}, any consistent estimator of the CIG used as a hard screen excludes the necessary link $e$ with probability tending to one. It is not necessary because, for fixed $b\ne a$, the fixed-level screen leads to recovery with probability tending to one although it does not estimate the CIG consistently. For example, $X_{t-2}$ has zero coefficient in the full regression for $Y_t$. By the argument of Theorem~2 its statistic is asymptotically standard normal, so the screen retains this pair with probability tending to $\alpha$ \citep{reale2002}.

The BIC screen does estimate the CIG consistently at any fixed parameter value. A zero partial correlation gives a statistic bounded in probability, whereas a nonzero one gives a statistic that grows at rate $\sqrt N$. Theorem~2 shows that this consistency is not uniform. When $0<|h|<h_0$ the BIC screen misses a genuine CIG link, and hence a structural link, even though unrestricted recovery remains consistent.

Simulation studies of screening should report how far it reduces the search space and how often it retains every true link. The inclusions~\eqref{incl} assume exact optimisation. With a heuristic search, extra candidates can change the result even when all true links survive.

Theorem~3 treats a single vanishing partial correlation and fixed $k$ and $p$. Several such links would lead to a joint normal probability, and a growing number of series would need uniform control of the regressions. The random systems and the data example show that a screen can remove important links, but how often this happens in applied work remains to be studied.

\section*{Data and code availability}
The data for Tables~\ref{sim} to~\ref{systems} are simulated. The \href{https://github.com/MarcoNZreal/gmsvar-replication/tree/v1.8/screening}{\underline{GitHub replication archive}~(v1.8)} contains the R scripts, individual results and instructions for reproducing Table~\ref{sim}, link retention rates and candidate counts. For that table we used R 4.5.0 with seed 17591. The R scripts, seeds and results for Tables~\ref{univ} and~\ref{order} and for the data example are in \url{https://github.com/MarcoNZreal/gmsvar-replication/tree/v1.8/screening-order-aware}, and those for Table~\ref{systems} are in \url{https://github.com/MarcoNZreal/gmsvar-replication/tree/v1.8/screening-more-series}. The macroeconomic data are also included and are distributed with the statsmodels library.

\section*{Use of AI tools in the research}
The authors used ChatGPT (OpenAI, Astra 6.2 and Astra 6.3) and Claude (Anthropic, Opus 5.5 and Opus 5.6) to assist with brainstorming, literature searches, mathematical constructions, proof development and verification, simulation design and programming. ChatGPT assisted with revising the proofs and R simulations. Claude assisted with checking the proofs, developing the larger-system simulation study and writing the code used to produce Figure~\ref{example}. Claude also proposed the design of the larger-system study and generated its simulation code.

The authors verified the mathematical arguments and numerical results. The computational procedures were checked against direct least-squares calculations and exhaustive enumeration. The results reported in Tables 2–6 were regenerated from the archived scripts. A separate implementation developed with Claude from the manuscript reproduced the results of Tables 2–4 within Monte Carlo error and the empirical example exactly.

\section*{AI use declaration}
Generative AI tools were used in the research and in preparing the manuscript, as described in the preceding section. The authors posed the research question and directed the work. They reviewed the output, verified the arguments and code, and take full responsibility for the published work. The authors thank OpenAI for providing complimentary access to ChatGPT through the ChatGPT for Academic Researchers program.

\end{document}